\documentclass[a4paper,
               headinclude=false,
               headsepline,
               footinclude=false,
               footsepline,
               plainfootsepline,
               abstract=true,
               twoside,
               11pt]{scrartcl}
\usepackage{scrlayer-scrpage}
\usepackage{amsmath,amssymb,amsthm}
\usepackage{hyperref}
\usepackage{libertinus}
\usepackage[T1]{fontenc}

\usepackage{tikz}
\usetikzlibrary{calc}
\newcommand{\cB}{\mathcal B}
\newcommand{\PG}[2][]{\operatorname{PG}_{#1}(#2)}
\newcommand{\HU}[3][]{\operatorname{HU}^{#1}_{#2}(#3)}
\newcommand{\Gr}[2]{\operatorname{Gr}_{#1}(#2)}

\newcommand{\NN}{\mathbb N}
\newcommand{\id}{\operatorname{id}}
\newcommand{\Pu}[1]{\operatorname{Pu}\ifx#1\empty\else(#1)\fi}
\newcommand{\Ng}[1]{\Fix{-#1}}

\newcommand{\form}[2]{\left\langle#1\left|#2\right.\right\rangle}
\DeclareFontEncoding{LS1}{}{}
\DeclareFontSubstitution{LS1}{stix}{m}{n}
\DeclareSymbolFont{symbols2}{LS1}{stixfrak} {m} {n}
\DeclareMathSymbol{\operp}{\mathbin}{symbols2}{"A8}
\makeatletter
\newcommand{\widebar}[1]{%
  {\mathchoice
    {\vbox
    {\m@th \ialign {##\crcr \noalign {\kern 1\p@ }\kern 1\p@ \hrulefill \crcr
        \noalign {\kern 1\p@ \nointerlineskip }%
        $\hfil \displaystyle {#1}\hfil $\crcr }}}
    {\vbox
    {\m@th \ialign {##\crcr \noalign {\kern 1\p@ }\kern 1\p@ \hrulefill \crcr
        \noalign {\kern 1\p@ \nointerlineskip }%
        $\hfil \textstyle {#1} $\crcr }}}
    {\vbox
    {\m@th \ialign {##\crcr \noalign {\kern 1\p@ }\kern 1\p@ \hrulefill \crcr
        \noalign {\kern 1\p@ \nointerlineskip }%
        $\hfil \scriptstyle {#1}\hfil $\crcr }}}
    {\vbox
    {\m@th \ialign {##\crcr \noalign {\kern 1\p@ }\kern 1\p@ \hrulefill \crcr
        \noalign {\kern 1\p@ \nointerlineskip }%
        $\hfil \scriptscriptstyle {#1}\hfil $\crcr }}}%
    }}
\makeatother
\let\gal\widebar
\newcommand{\transp}{\mathrm{t}}

\providecommand{\coloneqq}{:=}

\newcommand{\Char}{\operatorname{char}}
\newcommand{\Fix}[1]{\operatorname{Fix}(#1)}
\newcommand{\Gal}[2]{\operatorname{Gal}(#1|#2)}
\newcommand{\GL}[2]{\mathrm{GL}_{#1}#2}
\addtokomafont{title}{\rmfamily}
\addtokomafont{section}{\rmfamily}
\addtokomafont{subsection}{\rmfamily}
\addtokomafont{minisec}{\normalfont\rmfamily}
\swapnumbers
\newtheorem*{ress}{Main Results}
\newtheorem{theo}{Theorem}[section]
\newtheorem{prop}[theo]{Proposition}
\newtheorem{lemm}[theo]{Lemma}
\newtheorem{coro}[theo]{Corollary}
\theoremstyle{definition}
\newtheorem{defi}[theo]{Definition}
\newtheorem{defs}[theo]{Definitions}
\newtheorem{rems}[theo]{Remarks}
\newtheorem{exam}[theo]{Example}
\newtheorem{exas}[theo]{Examples}
\newtheorem*{acks}{Acknowledgements}

\newcommand{\set}[2]{\left\{\left.#1\strut\vphantom{#2}\,\right\vert#2\right\}}
\newcommand{\medset}[2]{\bigl\{#1\,\big\vert\,#2\bigr\}}
\newcommand{\smallset}[2]{\{#1\,\vert\,#2\}}

\title{Projective subspaces in hermitian unitals over division rings}
\author{Norbert Knarr, Linus Kramer, Markus J. Stroppel}
\newcommand{\keywords}[1]{\par\noindent%
    {\normalfont \bfseries Keywords: }#1}
\newcommand{\classification}[1]{\par\noindent%
  {\href{http://www.ams.org/mathscinet/2006/freeTools.html?version=2}%
    {\normalfont \bfseries Mathematics Subject Classification:
    }}#1}
\newcommand{\MSC}[1]{\href{http://www.ams.org/mathscinet/search/mscbrowse.html?code=#1}{#1}}

\begin{document}

\maketitle

\begin{abstract}
    \noindent%
    For any hermitian unital over a division ring, we show that
    there exists an O'Nan configuration in the unital precisely if
    the unital contains a projective plane, and characterize that
    case by a simple invariant of the hermitian form defining the
    unital. Examples over quaternion division rings are studied in
    detail. %
\end{abstract}

\classification{%
  \MSC{51A30}, 
  \MSC{51A20}, 
  \MSC{51A45}, 
  \MSC{17A75}. 
}%
\keywords{O'Nan configuration, hermitian unital, projective space,
  composition algebra, quaternion algebra, octonion algebra,
  division ring. }

\section*{Introduction}

In the field of Incidence Geometry, the name ``unital'' is used
for structures from two different (but overlapping) sources. On
the one hand, in Finite Geometry we have the combinatorial concept
of a $2-(q^3+1,q+1,1)$ design, i.e., an incidence structure with
$q^3+1$ points where any two points are in a unique block, and
each block has $q+1$ points. (Then each point is in~$q^2$ blocks,
and there are $q^2(q^2-q+1)$ blocks). %
These structures are called \emph{finite unitals}.

On the other hand, one takes the set of absolute points of a
suitable polarity of a projective space, the blocks are then the
non-trivial intersections of that point set with lines of the
space. These structures are called \emph{polar unitals}.

The overlap of these two sources contains the \emph{hermitian
  unitals}, as defined in~\ref{def:hermitianUnital} below.

It has been observed by O'Nan in~\cite{MR0295934} that a finite
hermitian unital never contains a Veblen-Young configuration (as
known from the axiomatic treatment of projective geometry,
see~\cite[6.2.1]{MR2761484}). In the context of unitals, those
configurations are since referred to as \emph{O'Nan
  configurations}, see~\ref{def:oNan} below. It has been noted
(e.g., see~\cite[Prop.\,2.2]{MR2795696}) that some hermitian
unitals over division rings contain O'Nan configurations, but
hermitian unitals over fields do not contain any such
configuration.  In~\cite{MR587626} it has been conjectured that
every non-hermitian finite unital contains an O'Nan configuration,
this has been verified for many of the known finite unitals (e.g.,
see~\cite{MR3208081} or~\cite{MR3954053}), but the conjecture is
still open for the general case.

The class of hermitian unitals with O'Nan configurations is not
void, we give explicit examples in
Section~\ref{sec:explicitExamples}, using quaternion division
rings, with their standard involution.  Extending the concept of
hermitian unitals, we also study polar unitals in octonion planes.

\begin{ress}
  Let\/ $\sigma$ be an involutory anti-automorphism of a division
  ring~$K$, and let\/~$f$ be a non-degenerate trace-valued
  $\sigma$-hermitian form of Witt index~$1$ on~$K^{n+1}$. %
  Then there exists a hermitian unital\/ $\HU[f]nK$. %

  We use a certain invariant $\Delta(f) \subset K$ and a
  distinguished set $I_\sigma$ of traces of the
  involution~$\sigma$; see Section~\ref{sec:forms} for
  definitions.

  In the present paper, we prove the following:

\begin{enumerate}
\item The hermitian unital\/ $\HU[f]nK$ contains an O'Nan
  configuration if, and only if, the unital admits a linearly
  induced embedding of the projective plane $\PG[2]F$ over the
  field\/~$F$ of fixed points of\/~$\sigma$ in the center
  of\/~$K$. See~\ref{lieExist} and~\ref{oNanCharacterized}
  (together with~\ref{higherRank} for the case $n>2$). %
\item The hermitian unital\/ $\HU[f]nK$ contains an O'Nan
  configuration precisely if\/ $\Delta(f) \cap I_\sigma \ne \emptyset$. %
  See~\ref{oNanCharacterized} and~\ref{higherRank}.
\item In particular, we obtain the known result that a hermitian
  unital over a (commutative) field\/~$K$ does not contain any O'Nan
  configurations. See~\ref{cor:commutative} and~\ref{higherRank}.
\item\label{bound}%
  The rank of projective spaces over~$F$ that admit a linearly
  induced embedding into~$\HU[f]nK$ is bounded above by
  $\dim_F\Ng\sigma$, %
  and by $\dim_F\Ng\sigma-1$ if\/ $\dim\Ng\sigma$ is even. %
See~\ref{restrictDimGeneralCor}.
\item We study involutory anti-automorphisms of a quaternion
  division ring~$H$ in detail. %
  The bound in~\ref{bound} %
  is attained for certain hermitian unitals\/ $\HU[f]3H$ with
  respect to the standard involution of~$H$
  (see~\ref{needOctonion} for the existence of a suitable form~$f$
  on~$H^4$). %
\item For any quaternion division ring~$H$, the possible hermitian
  unitals in $\PG[3]H$ are put in relation to polar unitals in an
  octonion plane $\PG[2]A$, where the octonion division
  algebra~$A$ is a suitable double of\/~$H$.
\end{enumerate}  
\end{ress}

For the reader's convenience, we collect information about
quaternion division rings and their anti-automorphisms in
Section~\ref{sec:composition}. We adopt a more general point of
view, and consider quaternion division rings as composition
algebras.  

\goodbreak
\section{Hermitian forms and hermitian unitals}
\label{sec:forms}

To avoid typographically cumbersome column vectors, we consider
left vector spaces over a division ring~$K$, with linear maps
operating from the right. Scalars from the division ring thus
operate from the left, the elements of $K^{n+1}$ are rows, and
matrices are applied from the right.

As usual, the projective space of rank~$n$ over~$K$ is the
incidence structure
$\PG[n]K \coloneqq {(\Gr1{K^{n+1}},\Gr2{K^{n+1}},{<})}$; here
$\Gr{d}V$ denotes the set of all $d$-dimensional vector subspaces
of the vector space~$V$. %

\begin{defs}
  Let $\sigma$ be an anti-automorphism of a division ring~$K$,
  with $\sigma^2 = \id \ne \sigma$. %
  A $\sigma$-hermitian form on~$K^{n+1}$ is a bi-additive map %
  $f\colon K^{n+1}\times K^{n+1} \to K \colon (v,w) \mapsto \form
  vw$ such that $\form{sv}w = s\form vw$ and
  $\form wv = {\form vw}^\sigma$ holds for all $s\in K$ and all
  $v,w\in K^{n+1}$. %
  The hermitian form~$f$ is called \emph{trace-valued} if
  $\smallset{\form vv}{v\in K^{n+1}}$ is contained in the set %
  $T_\sigma \coloneqq \smallset{t^\sigma+t}{t\in K}$ of
  $\sigma$-\emph{traces}. %

  If $f$ is a non-degenerate $\sigma$-hermitian trace-valued form
  of positive Witt index on~$K^{n+1}$ then there exists a
  hyperbolic pair, i.e. two vectors $u,v\in K^{n+1}$ with
  $\form uu = 0 = \form vv$ and ${\form uv=1}$. Using Witt's
  cancellation theorem~\cite[Th.\,5]{MR37285},
  see~\cite[p.\,21]{MR0072144}, we see that
  $\Delta(f) \coloneqq \set{\form xx}{x\in\{u,v\}^\perp}
  \smallsetminus\{0\}$ is an invariant of the isometry class
  of~$f$. %
  If $n=2$ and $f$ is not degenerate then $\Delta(f)$ is the orbit
  $\smallset{crc^\sigma}{c\in K\smallsetminus\{0\}}$ of any
  $r\in\Delta(f)$.  For general~$n$, the set $\Delta(f)$ is a
  union of such orbits.

  We use $\Ng\sigma \coloneqq \set{x\in K}{x^\sigma=-x}$. %
  The (possibly empty) set
  \[
    I_\sigma \coloneqq
    \set{xyz-zyx}{(x,y,z)\in\Ng\sigma^3}\smallsetminus\{0\}
  \]
  consists of $\sigma$-traces because $(xyz)^\sigma = -zyx$ holds
  for $(x,y,z)\in\Ng\sigma^3$.  Note that $I_\sigma$ is the union
  of orbits as above; indeed, we have
  $c(xyz)c^\sigma = cxc^\sigma(c^\sigma)^{-1}yc^{-1}czc^\sigma$,
  and $(tut^\sigma)^\sigma = tu^\sigma t^\sigma$ shows that
  $(x,y,z)\in\Ng\sigma^3$ is equivalent to
  $(cxc^\sigma,(c^\sigma)^{-1}yc^{-1},czc^\sigma) \in
  \Ng\sigma^3$. 

  The elements of %
  \( %
    P_f \coloneqq \set{Kv}{v\in K^{n+1}\smallsetminus\{0\}, \form vv=0} %
  \) %
  are called \emph{absolute points} in the projective space
  $\PG[n]K$, with respect to~$f$. 
\end{defs}

\begin{rems}\label{rems:tracevalued}
  If $\sigma$ acts non-trivially on the center~$Z$ of~$K$ (i.e.,
  if $\sigma$ is of the second kind) or if $\Char{K}\ne2$ then
  every $\sigma$-hermitian form is trace-valued (see~\cite[\S\,10
  p.\,19]{MR0072144} or~\cite[8.1.5]{MR0470099}). %

  If $f$ is non-degenerate then swapping $X\in\Gr{d}{K^{n+1}}$
  with its orthogonal space $X^\perp \coloneqq %
  \smallset{y\in K^{n+1}}{\forall x\in X\colon\form xy=0} \in
  \Gr{n+1-d}{K^{n+1}}$ is a polarity of~$\PG[n]K$, and the points
  in~$P_f$ are those that are absolute with respect to that
  polarity (in the sense of~\cite[IV.3]{MR0052795}). %
\end{rems}

\begin{rems}\label{tracevaluedCriteria}
  A $\sigma$-hermitian form
  $f\colon K^{n+1}\times K^{n+1}\to K\colon (x,y)\mapsto \form xy$
  is trace-valued if, and only if, there exists a basis $B$
  for~$K^{n+1}$ such that $\form bb$ is a trace, for each
  $b\in B$. (With respect to such a basis, the Gram matrix for the
  form is of the shape $L+L^{\transp\sigma}$, where $L$ is lower
  triangular, and $L^{\transp\sigma}$ is the matrix obtained by
  applying~$\sigma$ to each entry in the transpose~$L^\transp$
  of~$L$.)

  Now assume that~$f$ has positive Witt index. %
  If $n>1$ then $\bigcup P_f$ generates~$K^{n+1}$ if, and only if, the
  form~$f$ is trace-valued; see~\cite[\S\,11, 2), p.\,21]{MR0072144}. 
  
  For $n=2$ we obtain that $P_f$ contains non-collinear points
  precisely if~$f$ is trace-valued.

  If $n>2$ then $P_f$ may contain non-collinear points even if~$f$
  is not trace-valued; for instance, we may take an anisotropic
  form on~$K^1$ which is not trace-valued (such as $xsy^\sigma$,
  with $s \in \Fix\sigma\smallsetminus T_\sigma$), and form the
  orthogonal sum with a trace-valued form of Witt index~$1$
  on~$K^3$.

  See also~\cite[\S\,10, p.\,20]{MR0072144}.
\end{rems}

\begin{defs}\label{def:hermitianUnital}
  If~$f$ is non-degenerate and has Witt index~$1$ then $P_f$ is
  not empty, but contains no full line of that space. %
  In fact, the intersection of $P_f$ with the line joining two
  distinct points $Kv, Kw \in P_f$ is then
  $\medset{K(v+tw)}{t\form wv\in\Ng{\sigma}} \cup \{Kw\}$.  We
  call that set the \emph{block} joining the points~$Kv$
  and~$Kw$. %
  
  If $f$ is trace-valued, non-degenerate, and has Witt index~$1$,
  then the \emph{hermitian unital} $\HU[f] nK$ in $\PG[n]K$ is the
  incidence structure $(P_f,\cB_f,\in)$, where $\cB_f$ is the set
  of all joining blocks.
\end{defs}

\begin{rems}\label{standardForm}
  Let $f\colon K^{n+2}\times K^{n+2}\to K$ be a non-degenerate
  trace-valued $\sigma$-hermitian form of Witt index~$1$. %
  Then there exists a hyperbolic pair, see~\cite[\S\,11, 1),
  p.\,20]{MR0072144}.  Proceeding inductively, we see that there
  exists a basis for $K^{n+2}$ such that the Gram matrix for~$f$
  with respect to that basis is a block diagonal matrix of the
  form $\left(
      \begin{smallmatrix}
        J & 0 \\
        0 & M
      \end{smallmatrix}\right)$, where $J = \left(
      \begin{smallmatrix}
        0 & 1 \\
        1 & 0 
      \end{smallmatrix}\right)$, and $M$ is a diagonal $n\times n$
    matrix with diagonal entries in
    $T_\sigma\smallsetminus\{0\} \subset
    \Fix\sigma$.

    In particular, each non-degenerate trace-valued
    $\sigma$-hermitian form of Witt index~$1$ on $K^3$ is
    isometric to a $\sigma$-hermitian form %
    \(%
      h_{r,\sigma} \colon K^3\times K^3 \to K \colon %
      (u,v) \mapsto uM_rv^{\sigma\transp}, %
    \) %
    where $r \in T_\sigma\smallsetminus\{0\}$, and
    $M_r \coloneqq \left(
      \begin{smallmatrix}
        0 & 1 & 0 \\
        1 & 0 & 0 \\
        0 & 0 & r  
      \end{smallmatrix}
    \right)$. %
    We find $\Delta(h_{r,\sigma}) = %
    \set{crc^\sigma}{c\in K\smallsetminus\{0\}}$.

    Let~$m$ be one of the diagonal entries of~$M$. Then
    $m^\sigma = m$, and $fm^{-1}$ is a $\tau$-hermitian
    trace-valued form, with respect to the anti-automorphism
    $\tau\colon s\mapsto ms^\sigma m^{-1} = (m^{-1}sm)^\sigma$.
    With respect to the basis where the first basis vector is
    multiplied by~$m$ while the basis vectors after the
    second are permuted suitably, the form $fm^{-1}$ is described
    by a Gram matrix $\left(
      \begin{smallmatrix}
        J & 0 \\
        0 & M'
      \end{smallmatrix}\right)$ with a diagonal matrix~$M'$ whose
    first diagonal entry is~$1$; the other entries are in the set
    $\smallset{tm^{-1}}{t\in T_\sigma} = %
    \smallset{y^\sigma m^{-1}+ym^{-1}}{y\in K} = %
    \smallset{x^\tau+x}{x\in Km^{-1}} = %
    T_\tau$. %

    In particular, the $\sigma$-hermitian form $h_{r,\sigma}$ is
    similar to the $\tau$-hermitian form
    $h_{1,\tau} = h_{r,\sigma}r^{-1}$, where $\tau$ is given by
    $x^\tau = rx^\sigma r^{-1}$, and coincides with~$\sigma$
    precisely if $r$ lies in the center~$Z$ of~$K$. %
    See~\ref{identifyCompositionAlgebras} below for a discussion
    of the case where $T_\sigma\subseteq Z$. 
\end{rems}

\begin{defi}%
  Let $K$ be a division ring, and let $L$ be a subring of~$K$ that
  is also closed under inversion. Consider vector spaces $W$
  over~$K$ and~$V$ over~$L$.  A map $\eta\colon \Gr1V \to \Gr1W$
  is called a \emph{linearly induced embedding} of
  $\PG{V} = (\Gr1V,\Gr2V,<)$ into $\PG{W}$ if there exists an
  injective $L$-linear map $\lambda\colon V\to W$ and a basis $B$
  of $V$ such that $B^\lambda$ is linearly independent in~$W$, and
  $(Lv)^\eta = Kv^\lambda$ holds for each $v\in V\smallsetminus\{0\}$.

  Note that we require that~$L$ is a subring of~$K$. The more
  general situation of a (necessarily injective) ring homomorphism
  from~$L$ to~$K$ and an injective semilinear map would allow
  proper endomorphisms of rings.

  If $\HU[f]nK$ is a hermitian unital and $\eta\colon \Gr1V \to
  \Gr1{K^{n+1}}$ is a linearly induced embedding such that
  $\smallset{X^\eta}{X\in\Gr1V} \subseteq P_f$ then $\eta$ is
  called a \emph{linearly induced embedding} of $\PG{V}$ into
  $\HU[f]nK$.

  Two hermitian unitals $\HU[f]nK$ and $\HU[g]nK$ defined by forms
  $f\colon (u,v)\mapsto \form uv_f$ and
  $g\colon (u,v)\mapsto \form uv_g$
  are called
  \emph{projectively equivalent} if there exist $M\in\GL{n+1}K$
  and $m\in K^\times$
  such that $\form{uM}{vM}_f = \form uv_gm$, i.e., if the forms $f$
  and $g$ are similar.
\end{defi}

\section{O'Nan configurations and linearly induced embeddings}

\begin{defi}\label{def:oNan}
  An O'Nan configuration is a configuration of four distinct lines
  intersecting pairwise in six distinct points (this is known as a
  Veblen-Young configuration in the axiomatic theory of projective
  spaces; naming it after O'Nan honors the fundamental
  contribution~\cite{MR0295934} to the theory of unitals). %

\begin{figure}[h]
  \centering
  \begin{tikzpicture}
          [%
      xscale=1.8, %
      yscale=0.8, %
      every node/.append style={circle, fill=black, draw=black %
         , inner sep=1.2pt %
      }%
      ]%

    \node (A) at (0,0) {} ;%
    \node (B) at (2,0) {} ;%
    \node (C) at (1,1) {} ;%
    \node (BC) at ($(B)!.45!(C)$) {};%
    \node (CA) at ($(C)!.4!(A)$) {};%
    \node (X) at (intersection of A--BC and B--CA) {};%

    \draw (A) to (C) ;%
    \draw (B) to (C) ;%
    \draw (A) to (BC) ;%
    \draw (B) to (CA) ;%

  \end{tikzpicture}
  \caption{An O'Nan (or Veblen--Young) configuration}
\end{figure}
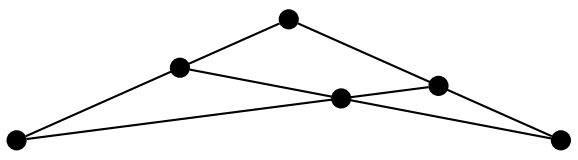
\end{defi}

If~$K$ is commutative, it is known (see~\cite{MR0295934} for the
finite case, and our Corollary~\ref{cor:commutative} below for the
general case) %
that $\HU[f] nK$ does not contain any O'Nan configuration.
Consequently, those unitals contain neither an affine space of
rank at least~$2$ and order greater than~$3$, nor a projective
space of rank at least~$2$.

We are going to show that hermitian unitals over division rings
not only may contain O'Nan configurations, but may contain
projective spaces of rank~$2$ or~$3$. In fact, the existence of an
O'Nan configuration in a hermitian unital is equivalent to a
linearly induced embedding of a projective plane into that unital
(see~\ref{oNanCharacterized} and~\ref{higherRank} below).

\begin{prop}\label{lieExist}
  Let\/~$\sigma$ be an involutory anti-automorphism of a division
  ring~$K$, and let\/~$F$ be the subfield of fixed elements
  of\/~$\sigma$ in the center of\/~$K$. %
  Assume that there exists $(x,y,z)\in\Ng\sigma^3$ such that
  $r \coloneqq xyz - zyx \ne 0$. Then $r\in T_\sigma$, the
  $\sigma$-hermitian forms $h_{r,\sigma}$ and
  \[
    f_{(x,y,z)} \colon K^3\times K^3\to K \colon %
    (u,v) \mapsto u\left(
      \begin{matrix}
        0 & x & y^{-1} \\
        -x & 0 & z \\
        -y^{-1} & -z & 0
      \end{matrix}\right)v^{\sigma\transp} 
  \]
  are isometric, and there is a linearly induced embedding of the
  projective plane $\PG[2]F$ into the hermitian unital\/
  $\HU[h_{r,\sigma}]2K$.
\end{prop}
\begin{proof}
  We first note that
  $r = xyz-zyx = xyz+(-z)(-y)(-x) = xyz+(xyz)^\sigma$ lies
  in~$T_\sigma$, and that $r\ne0$ implies $xyz\ne0$. %
  For
  \[
    D \coloneqq \left(
      \begin{matrix}
        x^{-1} & 0 & 0 \\
        0 & 1 & 0 \\
        zy & -zyx(xyz)^{-1} & zyxz^{-1}
      \end{matrix}
    \right) %
    \text{ and } %
    G \coloneqq
    \left(
      \begin{matrix}
        0 & x & y^{-1} \\
        -x & 0 & z \\
        -y^{-1} & -z & 0
      \end{matrix}\right) %
  \]
  we compute $DGD^{\sigma\transp} = M_r$, as defined
  in~\ref{standardForm}. %
  So the forms $f_{(x,y,z)}$ and~$h_{r,\sigma}$ are isometric.
  The non-degenerate form~$h_{r,\sigma}$ has Witt index~$1$, and
  is trace valued (see~\ref{tracevaluedCriteria}). %
  Thus the hermitian unital\/ $\HU[h_{r,\sigma}]2K$ is defined,
  and projectively equivalent to $\HU[f_{(x,y,z)}]2K$.

  Each element $u = (u_0,u_1,u_2) \in F^3$ satisfies
  \[
    \form uu = uGu^{\sigma\transp} = uGu^\transp =
    u_0xu_1
    +u_0y^{-1}u_2
    -u_1xu_0
    +u_1zu_2 
    -u_2y^{-1}u_0
    -u_2zu_1
    = 0
  \]
  because $F$ is contained in the center~$Z$ of~$K$.  For
  $u,v\in F^3 \smallsetminus\{(0,0,0)\}$ and $s,t\in K\smallsetminus\{0\}$
  we compare $su$ and $tv$ at a non-zero entry of~$u$, and see
  that $su = tv$ implies $s^{-1}t \in F$. So the map
  $\Gr1{F^3} \to \Gr1{K^3} \colon Fu \mapsto Ku$ is injective, and
  the identity map from $F^3$ to~$K^3$ gives a linearly induced
  embedding of the projective plane
  $\PG[2]F = (\Gr1{F^3},\Gr2{F^3},<)$ into the unital
  $\HU[f_{(x,y,z)}]2K$, as claimed.
\end{proof}

For planar hermitian unitals~$\HU[f]2K$, i.e., hermitian unitals
that are contained in the projective plane $\PG[2]K$, it suffices
to consider the forms $h_{r,\sigma}$ as in~\ref{standardForm}.

The assumption on~$r$ in~\ref{lieExist} amounts to the requirement
that $\Delta(h_{r,\sigma})$ has non-trivial intersection with (and
then is contained in)~$I_\sigma$.

\begin{theo}\label{oNanCharacterized}
  Let\/~$\sigma$ be an involutory anti-automorphism of a division
  ring~$K$, let\/~$F$ be the subfield of fixed elements
  of\/~$\sigma$ in the center of\/~$K$, %
  and consider a non-degenerate trace-valued $\sigma$-hermitian
  form~$f$ of Witt index~$1$ on~$K^3$.  Then the hermitian
  unital\/ $\HU[f]2K$ exists, and the following are equivalent. %
  \begin{enumerate}
  \item\label{xyzExist}%
    The intersection $\Delta(f)\cap I_\sigma$ is not empty.
  \item\label{embedPG2Fs}%
    There is a linearly induced embedding of\/ $\PG[2]F$ in
    $\HU[f]2K$.
  \item\label{oNanFs}%
    There is an O'Nan configuration in $\HU[f]2K$.
  \end{enumerate}
\end{theo}
\begin{proof}
  Assume that there exists $r\in \Delta(f)\cap I_\sigma$, as required
  in assertion~\ref{xyzExist}.  Picking a hyperbolic pair
  $u,v\in K^3$ and a vector $w\in\{u,v\}^\perp$ with
  $\form ww=r$, we see that~$f$ is isometric to the
  $\sigma$-hermitian form $h_{r,\sigma}$, as defined
  in~\ref{standardForm}. %

  From~\ref{lieExist} we thus infer that assertion~\ref{xyzExist}
  implies assertion~\ref{embedPG2Fs}.  Assertion~\ref{embedPG2Fs}
  implies assertion~\ref{oNanFs} since every projective plane
  contains an O'Nan configuration. %

  It remains to show that assertion~\ref{oNanFs} implies
  assertion~\ref{xyzExist}. %
  So assume that the point set $P_{f}$ of
  $\HU[f]2K$ contains the six points of an O'Nan
  configuration. Then $P_{f}$ contains a non-degenerate
  quadrangle, and the intersection points of two pairs of opposite
  sides of that quadrangle. In suitable coordinates for $\PG[2]K$,
  the points of that quadrangle are $K(1,0,0)$, $K(0,1,0)$,
  $K(0,0,1)$, $K(-1,1,1)$, and %
  the remaining two points of the O'Nan configuration are
  $K(-1,1,0)$ and $K(-1,0,1)$. As the first three points lie in
  the unital, the Gram matrix for~$f$ (with respect
  to the chosen basis) has the form
  \[
    G =
  \left(
    \begin{matrix}
      0 & a & b \\
      a^\sigma & 0 & c \\
      b^\sigma & c^\sigma & 0
    \end{matrix}\right). %
  \] %
  Evaluating at the last two points of the configuration, we obtain
  $a^\sigma+a=0$, $b^\sigma+b=0$, and then $K(-1,1,1)$ yields
  $c^\sigma+c=0$. %
  So $a,b,c$ lie in $\Ng\sigma$. %

  If $b=0$ then the first and third row of~$G$ are linearly
  dependent, and~$G$ is singular. This contradicts our hypothesis
  that~$f$ is non-degenerate. So $b\ne0$, and
  \[
    \left(
      \begin{matrix}
        1 & 0 & 0 \\
        -cb^{-1} & 1 & -ab^{-1} \\
        0 & 0 & 1
      \end{matrix}\right) %
    \left(
      \begin{matrix}
        0 & a & b \\
        -a & 0 & c \\
        -b & -c & 0
      \end{matrix}\right) %
    = %
    \left(
      \begin{matrix}
        0 & a & b \\
        0 & -cb^{-1}a+ab^{-1}c & 0 \\
        -b & -c & 0
      \end{matrix}\right).  %
  \]
  The latter matrix is non-singular precisely if  $ab^{-1}c-cb^{-1}a
  \ne0$. 

  The vectors $u = (-1,0,0)$ and $v = (0,0,b^{-1})$ form a
  hyperbolic pair for the form with Gram matrix~$G$, and
  $w \coloneqq (cb^{-1},-1,ab^{-1}) \in \{u,v\}^\perp$ gives
  $ab^{-1}c-cb^{-1}a = \form ww \in \Delta(f)\cap I_\sigma$.
\end{proof}

If $K$ is commutative then $xyz -zyx = 0$ holds for all
$x,y,z \in K$, and we have re-proved the known result: %

\begin{coro}\label{cor:commutative}
  If\/ $K$ is commutative then $\HU[f]2K$ does not contain O'Nan
  configurations. %
  \qed
\end{coro}

\goodbreak%
\begin{theo}\label{higherRank}
  Let\/ $g$ be a non-degenerate trace-valued $\sigma$-hermitian
  form of Witt index~$1$ on $K^{n+1}$, and let\/~$F$ be the
  subfield of fixed elements of\/~$\sigma$ in the center
  of\/~$K$. %
  The following are equivalent:
  \begin{enumerate}
  \item The hermitian unital\/ $\HU[g]nK$ contains an O'Nan
    configuration.
  \item The hermitian unital\/ $\HU[g]nK$ admits a linearly
    induced embedding of\/ $\PG[2]F$.
  \item The intersection $\Delta(g)\cap I_\sigma$ is not empty.
  \end{enumerate}
\end{theo}
\begin{proof}
  If there exists $r\in \Delta(g)\cap I_\sigma$, we pick a hyperbolic
  pair $u,v\in K^{n+1}$ and a vector $w\in\{u,v\}^\perp$ with
  $\form ww=r$. The restriction~$f$ of~$g$ to $Ku+Kv+Kw$ then
  satisfies the requirements of~\ref{lieExist}, and secures a
  linearly induced embedding of~$\PG[2]F$ into~$\HU[g]nK$.
  
  If the hermitian unital $\HU[g]nK$ admits a linearly induced
  embedding of~$\PG[2]F$ then the embedded subplane contains an
  O'Nan configuration.

  If the hermitian unital $\HU[g]nK$ contains an O'Nan
  configuration then that configuration is contained in a plane of
  $\PG[n]K$ (by the Veblen-Young axiom). The point set of that
  plane is $\Gr1{W}$ for some vector subspace~$W$ of dimension~$3$
  in~$K^{n+1}$. The restriction~$f$ of the form~$g$ to~$W$ has
  Witt index~$1$ (since $\Gr1W\cap P_g$ is not empty) and is
  non-degenerate (because $\Gr1W\cap P_g$ has more than one
  element). So the intersection of $P_g$ with $\Gr1W$ forms a
  hermitian unital~$\HU[f]2K$, and $\Delta(f) \subseteq I_\sigma$
  holds by~\ref{oNanCharacterized}. Now
  $\Delta(f) \subseteq \Delta(g)$ yields
  $\Delta(g)\cap I_\sigma \ne \emptyset$, as claimed.
\end{proof}

\begin{exas}\label{standardH}
  Let~$H$ be any quaternion division ring, with center~$R$ and
  standard involution~$\kappa$.  Then $T_\kappa = R$, and every
  trace-valued non-degenerate $\kappa$-hermitian form of Witt
  index~$1$ on~$H^3$ is similar to~$h_{1,\kappa}$,
  see~\ref{standardForm}. From~\cite[Lemma\,1.3]{MR3871471} we
  know that~$H$ consist of all products $xy$ with
  $x,y\in\Ng\kappa$. %
  So there exists $(x,y,z)\in\Ng\kappa^3$ with
  $xyz \notin \Ng\kappa$. %
  Then
  $0 \ne r\coloneqq xyz-zyx = xyz+(xyz)^\kappa \in T_\kappa = R$,
  and the form $h_{r,\kappa}$ is isometric to $h_{1,\kappa}r$.
  Now $r\in \Delta(h_{r,\kappa})$ and~\ref{oNanCharacterized}
  yield that there exists a linearly induced embedding
  of~$\PG[2]R$ into $\HU[h_{1,\kappa}]2H$.

  We give an explicit example in~\ref{exam:G3} in
  Section~\ref{sec:explicitExamples} below. %
\end{exas}

\goodbreak
\section{A bound on the rank of projective spaces in hermitian unitals}
\label{sec:generalCase}

Let $\sigma$ be an involutory anti-automorphism of a division
ring~$K$. The set $F \coloneqq Z\cap \Fix\sigma$ is a subfield of
the center~$Z$ of~$K$.  Let $m \in \NN\cup\{\infty\}$ denote the
dimension of the vector space $\Ng\sigma$ over~$F$.

\begin{theo}\label{restrictDimGeneral}
  Let\/
  $f\colon K^{n+1}\times K^{n+1}\to K\colon (u,v) \mapsto \form
  uv$ be a $\sigma$-hermitian form of Witt index~$1$. %
  Consider a linearly independent family
  $b_0,\dots,b_d \in K^{n+1}$. %
  
  If\/ $\form vv=0$ holds for each $v\in \sum_{\mu=0}^d Fb_\mu$
  then $d\le m$. %
  For even~$m$, we have $d<m$. %
\end{theo}
\begin{proof}
  The assertion is void if $m=\infty$, so we assume $m<\infty$.

  For $x = (x_0,\dots,x_d) \in K^{d+1}$, we write
  $\tilde{x} \coloneqq \sum_{\mu=0}^dx_\mu b_\mu \in K^{n+1}$. %
  Let $G \coloneqq (g_{\mu\nu})_{0\le \mu,\nu\le d}$ %
  be the $(d+1)\times (d+1)$ matrix with entries
  $g_{\mu\nu} \coloneqq \form{b_\mu}{b_\nu}$.  Then
  \(\form{\tilde{x}}{\tilde{y}} = xGy^{\sigma\transp} \) holds for
  all $x,y\in K^{d+1}$, and $G^{\sigma\transp} = G$ follows from
  the fact that $f$ is a $\sigma$-hermitian form.

  Our hypothesis says that $0 = xGx^{\sigma\transp} =
  xGx^{\transp}$ holds for all $x\in F^{d+1}$. So
  $G$ describes an alternating map from $F^{d+1}\times F^{d+1}$
  to~$K$, and $G^{\sigma\transp} = G =
  -G^\transp$ yields that each entry
  of~$G$ belongs to~$\Ng\sigma$. %
  Each diagonal entry in~$G$ is zero by our hypothesis.

  Pick any vector $z\in F^{d+1}\smallsetminus\{0\}$. The map
  $\lambda\colon F^{d+1} \to K\colon v\mapsto \form vz =
  vGz^{\transp}$ is $F$-linear, and its range is contained in
  $\Ng\sigma$. So the kernel $\ker\lambda$ has dimension at least
  $d+1-m$.

  If $d > m$ then there exists $y\in \ker\lambda \smallsetminus Fz$,
  and $\tilde{y}$ and $\tilde{z}$ are linearly independent
  over~$K$ because $b_0,\dots,b_d$ are linearly independent
  over~$K$. We have
  $\form{\tilde{y}}{\tilde{y}} = 0 = \form{\tilde{z}}{\tilde{z}}$
  since $y,z\in F^{d+1}$, and $\form{\tilde{y}}{\tilde{z}} = 0$
  because $y\in\ker\lambda$. Thus $\tilde{y}$ and~$\tilde{z}$ span
  a two-dimensional subspace of~$K^{n+1}$ that is totally
  isotropic with respect to the form~$f$. This contradicts our
  assumption on the Witt index.

  Now assume that $m$ is even. %
  Pick any non-zero $F$-linear form $\psi\colon \Ng\sigma \to
  F$. Then our assumptions yield that
  $(x,y) \mapsto (xGy^\transp)^\psi$ describes an alternating form
  on~$F^{d+1}$.  If $d=m$ then $d+1$ is odd, that form is
  degenerate, and we pick $z\in F^{d+1}\smallsetminus\{0\}$ with
  $\set{(xGz^\transp)^\psi}{x\in F^{d+1}} = \{0\}$. Then the range
  of~$\lambda$ is contained in~$\ker\psi$, and
  $\dim(\ker\lambda) \ge d+1-(m-1) = d-m+2 = 2$, and we reach a
  contradiction as above.  %
\end{proof}

\begin{coro}\label{restrictDimGeneralCor}
  If there is a linearly induced embedding of\/ $\PG[d]F$ in
  $\HU[f]nK$ then $d\le\dim_F\Ng\sigma$, %
  and\/ $d<\dim_F\Ng\sigma$ if the latter is even. %
\qed
\end{coro}

If $K$ is commutative then $F = \Fix\sigma$ and $m=1$.  In this
case, our result~\ref{restrictDimGeneralCor} yields (again) that
no hermitian unital over~$K$ allows any linearly induced embedding
of $\PG[2]F$. Our previous result~\ref{oNanCharacterized} directly
excludes O'Nan configurations.

We briefly state consequences of~\ref{restrictDimGeneralCor} for
the case where~$K$ is a quaternion division ring. See
Sections~\ref{sec:composition} and~\ref{sec:explicitExamples}
below for details.

\begin{coro}
  Let\/ $H$ be a quaternion division algebra over a field~$R$, and
  let\/~$f$ be a trace-valued non-degenerate $\kappa$-hermitian
  form of Witt index~$1$ on~$H^{n+1}$. %
  Assume that there is a linearly induced embedding of\/ $\PG[d]R$
  in the unital\/ $\HU[f]nH$. Then $d\le3$. %
  \qed
\end{coro}

\begin{coro}
  If\/ $\sigma$ is a non-standard\/ $R$-linear involutory
  anti-automorphism of a quaternion division algebra~$H$ over a
  field~$R$ with $\Char{R}\ne2$ then there are no linearly induced
  embeddings of\/ $\PG[2]R$ in the corresponding unitals; in fact,
  we have $\dim_R\Ng\sigma = 1$ in those cases. %
  \qed
\end{coro}

The non-standard $R$-linear involutory anti-automorphisms of a
quaternion division algebra~$H$ of characteristic two lead to
unitals in $\PG[2]H$ that are projectively equivalent to the
unital defined using the standard involution;
see~\ref{exas:linearInvolution}.

\begin{exas}
  Consider a quaternion division algebra~$H$ over a field~$R$ with
  an involutory anti-automorphism $\sigma$ that is not
  $R$-linear. Then $\alpha \coloneqq \kappa\sigma$ is an
  involutory automorphism of~$H$, the field~$R$ is a separable
  quadratic extension of
  $F \coloneqq R\cap\Fix{\alpha} = R\cap\Fix\sigma$,
  and~\ref{nonLinearInvolutions} yields $m = \dim_F\Ng\sigma = 4$;
  see also~\ref{exas:non-standard-non-linear}. %

  In this case, a linearly induced embedding of $\PG[d]F$ in a
  $\sigma$-hermitian unital is only possible if $d\le3$.  %
  Examples with $d=2$ exist,
  see~\ref{exas:non-standard-non-linear}. %
\end{exas}

  For every involutory anti-automorphism~$\sigma$ of the first
  kind on a division ring~$K$ of finite degree $e$ over its
  center~$Z$ (i.e., $\dim_ZK = e^2$), we have
  $\dim_Z\Ng\sigma \in
  \{\frac{e(e+1)}2,\frac{e(e-1)}2\}$. See~\cite[(2.6)]{MR1632779}. 

\goodbreak
\section{Composition algebras}
\label{sec:composition}

A \emph{composition algebra} is a not necessarily associative
algebra~$A$ over a field~$R$ with a multiplicative quadratic form
$N\colon A\to R$ such that the corresponding polar form
$(x|y)_N \coloneqq N(x+y)-N(x)-N(y)$ is a non-degenerate bilinear
form. %
We assume that~$A$ contains a multiplicative unit element~$1$;
this is no serious restriction (see~\cite[1.2]{MR4812310}). %
Orthogonality in~$A$ will be understood as orthogonality with
respect to that form. %
See~\cite[Sect.\,1]{MR1763974}.  The multiplicative form~$N$ is
called the \emph{norm} of the composition algebra.

The \emph{standard involution} of~$A$ is
$\kappa\colon x\mapsto\gal{x} \coloneqq (x|1)_N-x$. If $\dim A>1$
then $\kappa$ is an involutory anti-automorphism of~$A$, and we
have $N(x) = \gal{x}x = x\gal{x}$. We have $\Pu{A} \coloneqq
1^\perp = \Ng\kappa$. Note also that an element $x\in A$ is
invertible precisely if~$N(x)\ne0$; the inverse is then
$N(x)^{-1}\gal{x}$. The composition algebra is called \emph{split}
if the norm form is isotropic. In a non-split composition algebra,
every nonzero element is invertible. 

\begin{rems}\label{doubling}
  Each composition algebra can be obtained by repeated doubling,
  starting either from~$R$ (if $\Char{R}\ne2$), or from
  $R\times R$, or from a separable quadratic field extension
  $C|R$. %
  In particular, if~$A$ contains a composition subalgebra~$B$ then
  each $w\in B^\perp$ with $N(w)\ne0$ leads to a decomposition
  $A = B\oplus Bw$, and the multiplication in~$A$ is obtained
  (see~\cite[1.5.1]{MR1763974}) as
  \[
    (u+vw)(x+yw) \coloneqq ux-N(w)\gal{y}v +(yu+v\gal{x})w, \qquad
    \text{ for all $u,v,x,y\in B$.}
  \]
  The standard involution of~$A$ and the norm of~$A$ are then
  recovered from their restrictions to~$B$, as
  $\kappa \colon x+yw \mapsto \gal{x}-yw$, and
  $N(x+yw) = (x+yw)(x+yw)^\kappa = N(x)+N(w)N(y)$.

  Conversely, starting with any associative composition
  algebra~$B$ and prescribing any value $m\in R\smallsetminus\{0\}$ for
  $N(w)$, we obtain a composition algebra $A = B\oplus Bw$ with
  $N(w)=m$, called the $m$-double of~$B$. That $m$-double is a
  division algebra if, and only if, the quadratic form
  $q \colon B^2\to R\colon (x,y) \mapsto N(x+yw) =
  x\gal{x}+my\gal{y}$ is anisotropic.
\end{rems}

It is known (see~\cite{MR0059895}) that every composition algebra
has finite dimension, in fact, the dimension belongs to
$\{1,2,4,8\}$. Composition algebras of dimension~$4$ are called
\emph{quaternion algebras}, these algebras are associative but not
commutative.  Composition algebras of dimension~$8$ are called
\emph{octonion algebras}, these are not associative.

\enlargethispage{5mm}
\begin{lemm}\label{identifyCompositionAlgebras}
  Let\/~$K$ be a division ring with center~$Z$, let\/~$\sigma$ be
  an involutory anti-automorphism of\/~$K$, and consider the
  sets %
  $T_\sigma = \smallset{x^\sigma+x}{x \in K}$ and\/
  $D_\sigma \coloneqq \smallset{x^\sigma x}{x \in K}$. %
  The following conditions are equivalent:
  \begin{enumerate}
  \item\label{Kstandard}%
    $K$ is a composition algebra over the
    field\/ $F_\sigma \coloneqq \Fix\sigma \cap Z$, with~$\sigma$
    the standard involution of that composition algebra. %
  \item\label{centralNorms}%
    The set\/~$D_\sigma$ is contained in~$Z$.
  \item\label{centralTraces}%
    The set\/~$T_\sigma$ is contained in~$Z$.
  \end{enumerate}
\end{lemm}
\goodbreak
\begin{proof}
  In any case, the sets $T_\sigma$ and $D_\sigma$ are contained in
  $\Fix\sigma$ because $\sigma$ is an involution that preserves
  addition and reverts multiplication. %
  For the standard involution~$\kappa$ of any composition
  algebra~$A$ with center~$Z(A)$, we have
  $D_\kappa \subseteq T_\kappa \subseteq Z(A)$.  %
  
  If $D_\sigma \subseteq Z$ then $D_\sigma \subseteq F_\sigma$,
  and the map
  $q_\sigma\colon K\to F_\sigma \colon x \mapsto x^\sigma x$ is
  multiplicative because %
  $(xy)^\sigma(xy) = y^\sigma(x^\sigma x)y %
  = (x^\sigma x)(y^\sigma y)$. Clearly
  $q_\sigma(rx) = r^2q_\sigma(x)$ holds for all $r\in F_\sigma$
  and all $x\in K$. The polarization
  $(x|y)_\sigma \coloneqq q_\sigma(x+y)-q_\sigma(x)-q_\sigma(y) =
  x^\sigma y+y^\sigma x = x^\sigma y+(x^\sigma y)^\sigma$ is a
  symmetric $F_\sigma$-bilinear form. So~$q_\sigma$ is indeed a
  quadratic form. Now
  $0 = (x|y)_\sigma = x^\sigma y+(x^\sigma y)^\sigma$ means
  $x^\sigma y\in\Ng\sigma$, and $y\ne0$ then implies
  $x\in\Ng\sigma y^{-1} \ne K$. So the polarization of~$q_\sigma$
  is non-degenerate, and~$K$ is a composition algebra
  over~$F_\sigma$.  Let $\kappa\colon x\mapsto\gal{x}$ be the
  standard involution of the composition algebra~$K$.  The
  quadratic form~$q_\sigma$ is the norm form of~$K$, and coincides
  with $q_\kappa \colon x\mapsto \gal{x}x$. Thus the polarizations
  are the same:
  $x^\sigma y+y^\sigma x = (x|y)_\sigma = (x|y)_\kappa =
  \gal{x}y+\gal{y}x$. In particular, we have
  $x^\sigma = (x^\sigma+x)-x = (x|1)_\sigma-x = (x|1)_\kappa-x =
  (x^\kappa+x)-x = x^\kappa$. So $\sigma = \kappa$, indeed. %

  Now assume $T_\sigma \subseteq Z$.  Pick any non-trivial trace
  $t = x^\sigma+x \in T_\sigma$, and put $u\coloneqq
  xt^{-1}$. Then
  $1 = t^{-1}({x^\sigma+x}) = t^{-1}x^\sigma +t^{-1}x =
  (xt^{-1})^\sigma+xt^{-1} = u^\sigma+u$ is a trace. %
  For all $s\in K\smallsetminus\{0\}$, we note
  $s^\sigma s = s^\sigma(u^\sigma+u)s = %
  (s^\sigma us)^\sigma+s^\sigma us \in T_\sigma$, and thus
  $D_\sigma \subseteq Z$.  %
  The previous paragraph shows that~$K$ is a composition algebra,
  with standard involution~$\sigma$.
\end{proof}

  The main arguments in the proof of~\ref{identifyCompositionAlgebras}
  are due to~\cite[6.3, no.\,11]{MR0370350} and~\cite[8.13]{MR0470099}.

\begin{rems}
  For the set $D_\sigma$ in~\ref{identifyCompositionAlgebras}, we made a
  choice, preferring $x^\sigma x$ over $xx^\sigma$. However, we see
  from
  $\smallset{y^\sigma y}{y\in K} =
  \smallset{x^{\sigma^2}x^\sigma}{x \in K} = D_\sigma$ that this choice
  is insignificant.

  For the standard involution~$\kappa$ of a quaternion algebra
  over~$R$ with $\Char{R}=2$ we note
  $\Fix\kappa=\Ng\kappa = 1^\perp$ and $\dim_R\Fix\kappa = 3$,
  while the sets~$D_\kappa$ and~$T_\kappa$ considered
  in~\ref{identifyCompositionAlgebras} are contained in the
  center~$R$ of~$H$.

  In any case, every non-degenerate trace-valued $\kappa$-hermitian form of
  Witt index~$1$ on~$H^3$ is similar to the $\kappa$-hermitian
  form~$h_{1,\kappa}$, see~\ref{standardForm}. 

  Among all non-commutative division rings with involutory
  anti-automorphisms, the quaternion division rings with their
  standard involution are characterized by the fact that the
  similitudes involved here do never change the involutory
  anti-automorphism, see~\ref{identifyCompositionAlgebras}.
\end{rems}

\begin{exas}\label{exas:linearInvolution}
  Let $H$ be a quaternion division algebra over~$R$, and let
  $\sigma \ne \kappa$ be an $R$-linear involutory
  anti-automorphism of~$H$. Then $\sigma$ is of the form
  $\sigma = \kappa\hat{p}\colon x\mapsto p\gal{x}p^{-1}$, with
  some $p\in\Ng\kappa \smallsetminus R$.  Choose
  $e\in p^\perp \smallsetminus (1^\perp\cup R)$, then
  $C \coloneqq R+Re$ is a separable quadratic extension of~$R$
  contained in~$p^\perp$, and $H = C+Cp$ is the $N(p)$-double
  of~$C$. Without loss of generality, we may assume
  $\gal{e}+e = 1$. For $a,c\in C$ we find
  $(a+cp)^\sigma = a-\gal{c}p$, so
  $\Fix\sigma = p^\perp = p\Ng\kappa$, and $F_\sigma = R$. %
  
  The $R$-linear span of $D_\sigma$ contains the set of all
  squares in~$C$, and also
  $(1+ep)^\sigma(1+ep) = ({1-\gal{e}p})({1+ep}) =
  1+(e-\gal{e})p-\gal{e}^2p^2 \in C+(2e-1)p \subseteq
  p^\perp\smallsetminus C$. So that span coincides
  with~$p^\perp = \Fix\sigma$.

  If $\Char{R}\ne2$ then $T_\sigma = \Fix\sigma = p^\perp$ and
  $\Ng\sigma = Rp = \smallset{xyz}{x,y,z\in Rp}$. %
  Using our result~\ref{oNanCharacterized}, we see that hermitian
  unitals with respect to non-degenerate $\sigma$-hermitian forms
  of Witt index~$1$ on~$H^3$ do not contain any O'Nan
  configurations, while $\HU[h_{1,\kappa}]2H$ does contain such a
  configuration. So $h_{m,\sigma}$ is never similar
  to~$h_{1,\kappa}$, for any $m\in T_\sigma\smallsetminus\{0\}$.

  If $\Char{R}=2$ then $\Ng\sigma = \Fix\sigma$, and
  $T_\sigma = \smallset{x^\sigma+x}{x\in H} = Rp$.  For
  $r\in R\smallsetminus\{0\}$, mapping $(x_0,x_1,x_2)$ to
  $(x_0rp,x_1,x_2)$ gives an isometry from $h_{1,\kappa}rp$ to
  $h_{rp,\sigma}$; see~\ref{standardForm}. In the characteristic
  two case, every trace-valued, non-singular $\sigma$-hermitian
  form of Witt index~$1$ on~$H^3$ is thus similar
  to~$h_{1,\kappa}$.
\end{exas}

\begin{exas}\label{nonLinearInvolutions}
  Let $H$ be a quaternion division algebra over~$R$, and let
  $\sigma$ be an involutory anti-automorphism of~$H$ that is not
  $R$-linear. Then $\sigma|_R$ is an automorphism of~$R$, and $R$
  is a separable quadratic extension of~$F \coloneqq F_\sigma =
  \Fix\sigma\cap R$.
  In particular, there exists $r\in R$ with $r^\sigma+r=1$. For
  each $s\in \Fix\sigma$ we then have
  $s = (r^\sigma+r)s = r^\sigma s^\sigma +rs = (sr)^\sigma+sr$,
  and $\Fix\sigma = T_\sigma$ follows. %

  Now
  $\alpha \coloneqq \kappa\sigma$ is an automorphism of~$H$, and
  $\sigma = \kappa\alpha$.  One knows (see~\cite[1.3]{MR3019290})
  that $\alpha$ commutes with the standard
  involution~$\kappa\colon x\mapsto\gal{x}$ of~$H$. Thus
  $\id = \sigma^2 = (\kappa\alpha)^2 = \kappa^2\alpha^2 =
  \alpha^2$ shows that $\alpha$ is an involution.
  We have $F_\sigma = \Fix\alpha\cap R$, and $H$ and $\Fix\alpha$
  are algebras over~$F$. As $R$ has dimension~$2$
  over~$F$, we have $\dim_{F}H = 8$. 

  The map $\psi \colon H \to \Fix\alpha \colon x\mapsto x^\alpha+x$
  is ${F}$-linear, and has kernel $\Ng\alpha$. Thus
  $\dim_{F}\Fix\alpha + \dim_{F}\Ng\alpha \ge 8$. %
  
  If $\Char{R}\ne2$ then $H = \Fix\alpha+\Ng\alpha$, any
  $a\in (\Ng\alpha\cap R)\smallsetminus\{0\}$ leads to
  $\Fix\alpha = a\Ng\alpha$, and $\Ng\sigma = a\Fix\sigma$. %
  So $\dim_{F}\Fix\alpha = \dim_{F}\Ng\alpha = 4$, and
  $\Fix\sigma = \smallset{2x}{x\in\Fix\sigma} \subseteq T_\sigma
  \subseteq \Fix\sigma$ yields $T_\sigma = \Fix\sigma \ne R$. %

  If $\Char{R}=2$ then $\Ng\alpha = \Fix\alpha$ yields
  $\dim_{F}\Fix\alpha\ge4$. %
  We also obtain $\Ng\sigma=\Fix\sigma=T_\sigma$, and
  $8 = \dim_F\Ng\sigma+\dim_FT_\sigma =
  \dim_F\Fix\sigma+\dim_F\Fix\sigma$ yields $\dim_FT_\sigma=4$.

  We return to the case of general characteristic. %
  In~$H$, the centralizer of any element $u\notin R$ is a
  quadratic extension field of~$R$; its dimension over~$F$ is
  $2\dim_FR = 4 \le \dim_F\Fix\alpha$. As $R$ is not contained in
  $\Fix\alpha$, we obtain that the $F$-algebra $\Fix\alpha$ is not
  commutative, in particular, we have
  $\Fix\alpha \not\subseteq \Fix\kappa$.
  
  For each $x\in\Fix\alpha$, we use
  $(\gal{x}x)^\alpha = \gal{x^\alpha}x^\alpha = \gal{x}x$ to see
  $\gal{x}x\in \Fix\alpha\cap R =
  F$. Then~\ref{identifyCompositionAlgebras} yields %
  that $\Fix\alpha$ is a composition algebra, with standard
  involution $\kappa|_{\Fix\alpha} = \sigma|_{\Fix\alpha}$. As
  $\Fix\alpha$ is associative but not commutative, we obtain that
  $\Fix\alpha$ is a quaternion algebra over its center~$Z$, which
  contains~$F$. So
  $8 = \dim_FH > \dim_F\Fix\alpha = \dim_Z\Fix\alpha \cdot \dim_FZ
  = 4\cdot\dim_FZ$ yields $\dim_FZ \le 1$, and then $Z=F$.  %
\end{exas}

While every plane $\PG[2]H$ contains hermitian unitals, the
existence of unitals in quaternion spaces of higher rank depends
on arithmetic properties, as follows. 

\goodbreak%
\begin{prop}\label{needOctonion}
  Let\/ $B$ be an associative non-split composition algebra
  over~$R$, with non-trivial standard involution
  $\kappa \colon x\mapsto \gal{x}$. %
  The following are equivalent. %
  \begin{enumerate}
  \item\label{existWitt1H4}%
    There exists a non-degenerate trace-valued $\kappa$-hermitian
    form on~$B^4$ with Witt index~$1$.
  \item\label{existAnisotropic}%
    There exists $m\in R$ such that the quadratic form
    $q \colon B^2\to R \colon (x,y) \mapsto x\gal{x}+my\gal{y}$
    is anisotropic.
  \item\label{existOctonion}%
    There exists a non-split composition algebra~$A$ over~$R$ with
    $\dim_RA = 2\dim_RB$ containing a
    subalgebra isomorphic to~$B$.
  \end{enumerate}
\end{prop}
\begin{proof}
  Assume that there exists a $\kappa$-hermitian form
  $f\colon B^4 \times B^4 \to B\colon (x,y)\mapsto \form xy$ with
  Witt index~$1$ which is non-degenerate, and trace-valued. Choose
  $b_0, b_1 \in B^4$ with $\form{b_0}{b_0} = 0 = \form{b_1}{b_1}$
  and $\form{b_0}{b_1} = 1$ (this is possible because~$f$ is
  trace-valued). For each
  $b_2\in \{b_0,b_1\}^\perp \smallsetminus \{0\}$ we have
  $0 \ne \beta_2 \coloneqq \form{b_2}{b_2}$ because $f$ has Witt
  index~$1$, and $\beta_2 \in R$ holds because~$f$ is
  trace-valued. Now choose
  $b_3 \in \{b_0,b_1,b_2\}^\perp \smallsetminus \{0\}$, and note that
  likewise
  $\beta_3 \coloneqq \form{b_3}{b_3} \in R \smallsetminus\{0\}$.  Put
  $m \coloneqq \beta_2^{-1}\beta_3$, then the quadratic form
  $q \colon B^2 \to R \colon (u_2,u_3) \mapsto
  \form{(0,0,u_2,u_3)}{(0,0,u_2,u_3)} = u_2\beta_2\gal{u_2} +
  u_3\beta_3\gal{u_3} = \beta_2(u_2\gal{u_2} + mu_3\gal{u_3})$ is
  anisotropic, and we have shown that~\ref{existWitt1H4}
  implies~\ref{existAnisotropic}.

  Assume that there is $m\in R$ such that the quadratic
  form $q \colon B^2\to R \colon (x,y) \mapsto x\gal{x}+my\gal{y}$
  is anisotropic. Then the $m$-double~$A$ of~$B$ (as
  in~\ref{doubling}) is a composition algebra, and the norm form
  of~$A$ is isometric to~$q$. So the norm form is anisotropic, and
  assertion~\ref{existOctonion} follows.

  Finally, if a non-split composition algebra~$A$ as
  in~\ref{existOctonion} exists with a subalgebra isomorphic
  to~$B$, we pick $w\in B^\perp\smallsetminus\{0\}$, and write
  $A = B\oplus Bw$ as a double of~$B$.  The norm form of~$A$ is
  then $N(x+yw) = N(x)+N(w)N(y)$. As $N(w)$
  lies in $R = T_\kappa$, the $\kappa$-hermitian form on~$B^4$
  with Gram matrix $\left(
    \begin{smallmatrix}
      0 & 1 & 0 & 0 \\
      1 & 0 & 0 & 0 \\
      0 & 0 & 1 & 0 \\
      0 & 0 & 0 & N(w)
    \end{smallmatrix}\right)$ is  trace-valued.
  As~$A$ is non-split, that form is non-degenerate, and has Witt
  index~$1$, as required in~\ref{existWitt1H4}.
\end{proof}

\section{Existence of projective spaces in quaternion unitals}
\label{sec:explicitExamples}

Let $H$ be a quaternion division ring with center~$R$, and standard
involution $\kappa\colon x\mapsto \gal{x}$. %
Each two-dimensional subalgebra~$C$ of~$H$ is a subfield, and of
course an extension of degree~$2$ over~$R$. %
That field extension is separable precisely if~$C$ is not
contained in $\Fix\kappa$, the restriction of~$\kappa$ is the
generator of the Galois group $\Gal{C}{R}$. %
In particular, the separable ones among the two-dimensional
subalgebras are those of the form $C_e \coloneqq R+Re$ with
$e\in H\smallsetminus R$ and ${\gal{e}+e} \ne 0$. For any such
subalgebra, we have $H = C_e+C_ej$ for each non-zero
$j\in C_e^\perp = %
\set{x\in H}{\forall c\in C_e\colon \gal{x}c+\gal{c}x=0}$, and
$jc = \gal{c}j$ holds for each $c\in C_e$ since
$C_e^\perp \subset 1^\perp$.

\begin{theo}\label{restrictDim}
  Consider a quaternion division ring~$H$ with center~$R$ and
  standard involution~$\kappa$, and a non-degenerate trace-valued
  $\kappa$-hermitian form $f\colon H^{n+1}\times H^{n+1}\to H$ of
  Witt index~$1$. %
  Let\/ $C$ be a two-dimensional separable subalgebra of\/~$H$,
  and let\/ $b_0,\dots,b_d \in H^{n+1}$ be linearly independent
  over~$H$. %
  If\/ $\medset{Hv}{v\in 
    \sum_{\mu=0}^d Cb_\mu %
    \smallsetminus\{0\}}$ is contained in $\HU[f]{n}H$ then
  $d\le1$. %
\end{theo}
\begin{proof}
  We extend the given linearly independent family to a basis
  $b_0,\dots,b_{n}$ of $H^{n+1}$.  Let $G$ be the Gram matrix
  describing the hermitian form~$f$ with respect to that basis.
  We pick $j\in C^\perp \smallsetminus\{0\}$, and write $G = T+Sj$,
  where $T$ and $S$ have entries from~$C$. Then $T$ is hermitian,
  and $S$ is skew-symmetric: $Sj = \gal{Sj}^\transp =
  \gal{j}\gal{S}^\transp = -j\gal{S}^\transp = -S^\transp j$
  yields $S = -S^\transp$.

  The matrices $T$ and $S$ have block structure $T = \left(
    \begin{smallmatrix}
      D & E \\
      \gal{E}^\transp & F
    \end{smallmatrix}\right)$ and $S = \left(
    \begin{smallmatrix}
      X & Y \\
      -Y^\transp & Z \vphantom{\gal{E}^\transp}
    \end{smallmatrix}\right)$, where $D,X\in C^{(d+1)\times(d+1)}$, and
  $E,F,Y,Z$ are blocks of suitable size, also with entries from~$C$.
  The matrices $D,F$ are hermitian, and $X,Z$ are skew-symmetric.

  Assume that\/ $\medset{Hv}{v\in \sum_{\mu=0}^d Cb_\mu %
    \smallsetminus\{0\}}$ consists of points in $\HU[f]{n}H$. Then
  the bi-additive map
  $g\colon C^{d+1}\times C^{d+1}\to C\colon (u,v)\mapsto
  uD\gal{v}^\transp$ is $\kappa$-hermitian and alternating (since
  $uD\gal{u}^\transp =0$ holds for each $u\in C^{d+1}$). So~$g$ is
  bilinear and hermitian, and $D=0$ follows. %
  By our hypothesis, the form described by~$X$ on~$C^{d+1}$ is
  alternating. If $d>1$ then that alternating form has Witt index
  at least~$2$, %
  and we find linearly independent $u,v\in C^{d+1}$ with
  $uXv^\transp =0$. We pad $u$ and $v$ with zeros to obtain
  $\tilde{u},\tilde{v}\in C^{n+1} < H^{n+1}$. For $t,s\in H$, we
  then obtain
  $(t\tilde{u})G(\gal{s\tilde{v}})^\transp = tuXv^\transp j\gal{s}
  = 0$. So $H\tilde{u}+H\tilde{v}$ is a two-dimensional totally
  isotropic subspace of~$H^{n+1}$, contradicting our assumption on
  the Witt index.
\end{proof}

\begin{rems}
  The projective lines over quadratic subfields (as
  in~\ref{restrictDim}) form an interesting geometry,
  albeit not a linear space (see~\cite[Kapitel\,IV,
  \S\,2]{MR0353137}).

  Consider a quaternion division algebra~$H$ with standard
  involution~$\kappa$, and an arbitrary two-dimensional
  subalgebra~$C$ of~$H$. %
  Let $f\colon H^n\times H^n\to H\colon (x,y)\mapsto\form xy$ be a
  non-degenerate, trace-valued $\kappa$-hermitian form of Witt
  index~$1$.  If $Hv$ and $Hw$ are distinct points in $P_f$ then
  $t\coloneqq \form vw\ne0$.  Pick $a\in C^\perp t^{-1}$, then
  $\form{av}w = at \in C^\perp = Cat$, and $atc = \gal{c}at$ holds
  for each $c\in C$. %
  For $d,c\in C$, we thus have
  $dat\gal{c} = dcat\in Cat = C^\perp \subseteq 1^\perp$. %

  We use $\form vv=0=\form ww$ to compute %
  \[%
    \form{dav+cw}{dav+cw} = da\form vw\gal{c} + \gal{da\form
      vw\gal{c}} = dat\gal{c} + \gal{dat\gal{c}} = dcat+\gal{dcat}
    = 0 . %
  \]
  The block joining $Hv$ and
  $Hw = H(a^{-1}w)$ in the unital therefore contains the point set %
  \[%
    \begin{array}{rcl}
      L_a &\coloneqq
      & \set{H(dav+cw)}{(d,c)\in C^2\smallsetminus\{(0,0)\}}
      \\[1ex]
          &=
      & \set{H(a^{-1}dav+a^{-1}caa^{-1}w)}{(d,c)\in
        C^2\smallsetminus\{(0,0)\}}
      \\[1ex]
          &=
      &  \set{H(fv+ea^{-1}w)}{(f,e)\in (a^{-1}Ca)^2\smallsetminus\{(0,0)\}}. %
    \end{array}
  \] 
  For each two-dimensional subalgebra~$C$, every block of
  $\HU[f]nH$ is thus a union of Baer sublines; i.e. of linearly
  induced embeddings of the projective lines over certain
  conjugates of~$C$ in~$H$. Sublines with respect to different
  conjugates of~$C$ intersect either in a subline with respect
  to~$R$, or in at most one point.
\end{rems}

Let $H$ be a quaternion division ring with center~$R$, and
standard involution $\kappa\colon x\mapsto \gal{x}$. %
Choose $e\in H\smallsetminus R$ with $e+\gal{e} = 1$, then
$i \coloneqq \gal{e}-e = 1-2e \in \Pu{C_e} \smallsetminus\{0\}$. %
Pick $j\in C_e^\perp\smallsetminus \{0\}$. %
Then $ej = j\gal{e}$ and $ij = -ji$ both lie in
$C_ej \subseteq \Pu{H}$.

We have $i,ej,j\in\Pu{H}$. However, $i(ej)j = iej^2 \in ieR$ and
$ie+\gal{ie} = -(2e-1)^2 \ne 0$ yield $i(ej)j \notin\Pu{H}$, and
$i(ej)j \ne j(ej)i$ follows. %
From~\ref{oNanCharacterized} we thus know that each
$\kappa$-hermitian unital in $\PG[2]H$ contains O'Nan
configurations and admits a linearly induced embedding of\/
$\PG[2]R$. %
We give an explicit example in~\ref{exam:G3}, and extend this
(in~\ref{exam:G4}) to an example of a linearly induced embedding
of\/ $\PG[3]R$ %
in a $\kappa$-hermitian unital in~$\PG[3]H$. %

\begin{exam}\label{exam:G3}
  The matrix $G_3 = \left(
    \begin{smallmatrix}
      0 & i & j \\
      -i & 0 & ej \\
      -j & -ej & 0 
    \end{smallmatrix}
  \right)
  = \left(
    \begin{smallmatrix}
      0 & i & 0 \\
      -i & 0 & 0 \\
      0 & 0 & 0 
    \end{smallmatrix}
  \right) + \left(
    \begin{smallmatrix}
      0 & 0 & 1 \\
      0 & 0 & e \\
      -1 & -e & 0
    \end{smallmatrix}
  \right)j$ %
  is $\kappa$-hermitian, %
  and $\left(
    \begin{smallmatrix}
      1 & 0 & 0 \\
      -je & j & 0 \\
      je & -j & -i
    \end{smallmatrix}
  \right) %
  \left(
    \begin{smallmatrix}
      0 & i & j \\
      -i & 0 & ej \\
      -j & -ej & 0 
    \end{smallmatrix}
  \right) %
  = %
  \left(
    \begin{smallmatrix}
      0 & i & j \\
      -ji & -jei & 0 \\
      0 & -ji^2 & 0 
    \end{smallmatrix}
  \right)$ %
  shows that $G_3$ is non-singular.

  The $\kappa$-hermitian form %
  \(%
  f \colon H^3\times H^3 \to H\colon (u,v) \mapsto
  uG_3\gal{v}^\transp %
  \) %
  is thus non-degenerate, and it clearly has Witt index~$1$.  
  For $u = (r,s,t)\in R^3$, we compute
  \[
    uG_3\gal{u}^\transp = uG_3u^\transp =
    -sir-tjr+ris-tejs+rjt+sejt = 0.
  \]
  So the point set $\set{Hu}{u\in R^3\smallsetminus\{0\}}$ is contained
  in the unital $\HU[f]2H$ defined by the hermitian form
  $f\colon H^3\times H^3 \to H \colon (u,v) \mapsto
  uG_3\gal{v}^\transp$. That point set carries a projective plane
  isomorphic to $\PG[2]R$. %
  Each line in that projective plane consists of points of the
  unital, and that line is contained in a block of the unital.

  Every non-degenerate trace-valued $\kappa$-hermitian form of
  Witt index~$1$ on~$H^3$ is similar to the form considered here,
  see~\ref{standardForm}. %
\end{exam}

\begin{exam}\label{exam:G4}
  Our general assumption $j\in C_e^\perp$ yields that
  $n \coloneqq -j^{-2} = N(j)^{-1}$ lies in~$R$, and
  $ej = j\gal{e}$ lies in $C_ej \subseteq \Pu{H}$. %
  We assume that there exists $m\in R$ such that the quadratic
  form
  $q \colon H^2 \to R \colon (u,v) \mapsto u\gal{u}+mv\gal{v}$ is
  anisotropic %
  (this is equivalent to the existence of an octonion division
  algebra containing $H$ as a subalgebra,
  see~\ref{needOctonion}). %
  Put $k \coloneqq e^2m+n \in C_e$, then
  $ejm\gal{e} - j^{-1} = kj \in C_ej \subseteq \Pu{H}$. %
  As $m,n\in R^\times$ and $e^2 = e-e\gal{e} \notin R$, we have
  $k\ne0$.
  
  The matrix
  \[
    G_4 = \left(
    \begin{matrix}
      0 & j & i & meij \\
      -j & 0 & -eij & i \\       
      -i & eij & 0 & i^2kj \\
      -meij & -i & -i^2kj & 0 \\
    \end{matrix}\right) %
  \]
  is $\kappa$-hermitian, and the hermitian form
  $f\colon H^4\times H^4\to H\colon (u,v) \mapsto
  uG_4\gal{v}^\transp$ restricts to an alternating map %
  on the $R$-vector subspace~$R^4$.

  The vectors $(1,0,0,0)$ and $(0,1,0,0)$ span a hyperbolic plane
  with respect to~$f$.  The matrix product
  \[
    \left(
      \begin{matrix}
        -ei & -ij^{-1} & 1 & 0 \\
        ij^{-1} & -mei & 0 & 1
      \end{matrix}
    \right) %
    G_4 = \left(
      \begin{matrix}
        0 & 0 & -i^2 & 0 \\
        0 & 0 & 0 & -i^2m
      \end{matrix}
    \right)  %
  \]
  shows that the restriction of the form $f$ to the orthogonal
  space $V \coloneqq \{(1,0,0,0),(0,1,0,0)\}^\perp$ is
  anisotropic, by our assumption on~$m$ (we use
  $-i^2 = N(i) \in R\smallsetminus\{0\}$ here). Thus we see that~$f$ is
  non-degenerate, and has Witt index~$1$. %
  So $\HU[f]3H$ is a hermitian unital.

  Using the decomposition
  \[
    G_ 4 = %
    \left(
      \begin{matrix}
        0 & 0 & i & 0 \\
        0 & 0 & 0 & i \\
        -i & 0 & 0 & 0 \\
        0 & -i & 0 & 0 \\       
      \end{matrix}\right) %
    + \left(
      \begin{matrix}
        0 & 1 & 0 & mei \\
        -1 & 0 & -ei & 0 \\       
        0 & ei & 0 & i^2k \\
        -mei & 0 & -i^2k & 0 \\
      \end{matrix}\right) %
    j = A+Bj   %
  \]
  with alternating matrices $A,B\in C_e^{4\times4}$, we see that
  the restriction of $f$ to $R^4$ is alternating. %
  So the point set $\set{Hu}{u\in R^4\smallsetminus\{0\}}$ is contained
  in that unital, and we have found a linearly induced embedding
  of~$\PG[3]R$ in $\HU[f]3H$. %
\end{exam}

\begin{exas}\label{exas:non-standard-linear}
  Every quaternion algebra admits $R$-linear involutory
  anti-automorphisms %
  obtained as the composition $\sigma = \kappa\hat{p}$ of the
  standard involution~$\kappa$ with the inner
  automorphism~$\hat{p}$ given by conjugation with an invertible
  pure element~$p$ outside the center of~$H$;
  see~\ref{exas:linearInvolution}.

  If $\Char H = 2$ then both $\Ng\kappa = \Fix\kappa = \Pu H$ and
  $\Ng{\kappa\hat{p}} = \Fix{\kappa\hat{p}} = p^\perp$ have
  dimension~$3$ over~$R$. We find
  $\set{v+v^{\kappa\hat{p}}}{v\in H} = Rp$.  The
  $\kappa\hat{p}$-hermitian form with Gram matrix $\left(
    \begin{smallmatrix}
      0 & 1 & 0 \\
      1 & 0 & 0 \\
      0 & 0 & p \\
    \end{smallmatrix}\right)$ %
  is trace-valued, but the $\kappa\hat{p}$-hermitian form~$g$ with
  Gram matrix $\left(
    \begin{smallmatrix}
      0 & 1 & 0 \\
      1 & 0 & 0 \\
      0 & 0 & 1 \\
    \end{smallmatrix}\right)$ is not (and the set~$P_g$ of
  absolute points is contained in a line).

  If $\Char{H} \ne 2$ then $\Fix{\kappa\hat{p}} = p^\perp$ has
  dimension~$3$ over~$R$, and $\Ng{\kappa\hat{p}} = Rp$.  For
  arbitrary $x,y,z\in Rp$, we use $p^2\in R$ to obtain
  $xyz \in p^2Rp = Rp$.
  So~\ref{oNanCharacterized} yields that no
  $\kappa\hat{p}$-hermitian unital in $\PG[2]H$ contains an O'Nan
  configuration. %
  In fact, it is known that the corresponding unital in $\PG[2]H$
  is isomorphic to a unital in the projective space~$\PG[3]C$ over a
  (commutative) field $C \subseteq p^\perp$, see~\cite[Sect.\,6]{MR3200355},
  \cite{MR4813516}.
\end{exas}

\begin{exas}\label{exas:non-standard-non-linear}
  Let~$\sigma$ be an involutory anti-automorphism of~$H$ that is
  not linear over the center~$R$ of~$H$, and assume that~$f$ is a
  non-degenerate $\sigma$-hermitian form of Witt index~$1$. %
  Then~$f$ is trace-valued, and the projective plane $\PG[2]H$ can
  be reconstructed from the unital $\HU[f]2H$; every automorphism
  of $\HU[f]2H$ is induced by a semi-similitude of the form~$f$
  (see~\cite[5.6, 6.1]{MR2241352}). %
  Consequently, two such unitals are isomorphic as abstract
  incidence structures if, and only if, the corresponding forms
  are semi-similar.

  It seems that not much more is known about such unitals. %
  However, we find linearly embedded planes: %
  there is $r\in T_\sigma\smallsetminus\{0\}$ such that the form $f$ is
  isometric to $h_{r,\sigma}$, and then similar to
  $h_{r,\sigma}r^{-1} = h_{1,\tau}$ as in~\ref{standardForm}. The
  involution~$\tau$ is again not linear over~$R$, and
  $\alpha \coloneqq \kappa\tau$ is an involutory automorphism
  of~$H$ that acts non-trivially on~$R$. %
  From~\ref{nonLinearInvolutions} we know that
  $D \coloneqq \Fix\alpha$ is a quaternion division algebra over
  $F\coloneqq R\cap D$, and the restriction~$\delta$ of~$\tau$
  to~$D$ is the standard involution on~$D$.  The restriction of
  the form~$h_{1,\tau}$ to the $D$-linear span of the standard
  basis vectors is the form $h_{1,\delta}$, and
  $\HU[h_{1,\delta}]2D$ admits a linearly induced embedding
  of~$\PG[2]F$, by~\ref{standardH}.  So
  $\HU[f]2H \cong \HU[h_{r,\sigma}]2H \cong \HU[h_{1,\tau}]2H$
  admits a linearly induced embedding of\/ $\PG[2]F$. %
\end{exas}

\section{Octonion unitals}
\label{sec:octonions}

An \emph{octonion algebra} over~$R$ is a composition algebra~$A$
of dimension~$8$ over~$R$; see Section~\ref{sec:composition}.
Recall from~\ref{needOctonion} that the existence of an
anisotropic $\kappa$-hermitian %
form on~$H^2$, as required in~\ref{exam:G4}, %
is equivalent to the existence of a non-split octonion algebra
that contains~$H$. 

\begin{exam}
  Assume that $A$ is a non-split octonion algebra over~$R$, and
  let $H$ be any quaternion subalgebra in~$A$.  The unital in
  $\PG[2]A$ defined by the standard involution %
  (see, e.g.,~\cite[2.5]{MR3200355}) %
  clearly contains a quaternion unital~$\HU[f]2H$, and thus a
  projective plane over~$R$. %
\end{exam}

\begin{theo}
  Let\/~$\kappa$ be the standard involution of a quaternion
  division algebra~$H$ over~$R$, with $\Char{R}\ne2$. %
  If there exists a $\kappa$-hermitian unital\/~$\HU[f]3H$
  in~$\PG[3]H$ then there exists an octonion division algebra~$A$
  and a polar unital in $\PG[2]A$ that is isomorphic
  to~$\HU[f]3H$.
\end{theo}
\begin{proof}
  The form $f\colon H^4\times H^4\to H$ defining the unital $\HU[f]3H$
  is a trace-valued, non-degenerate $\kappa$-hermitian form of Witt
  index~$1$. So there exists a hyperbolic pair, and the orthogonal
  space to that pair in~$H^4$ carries an anisotropic
  $\kappa$-hermitian form. As the form~$f$ is trace-valued, that
  anisotropic form is (in suitable coordinates) described by the Gram
  matrix $G \coloneqq \left(
    \begin{smallmatrix}
      a & 0 \\
      0 & c \\
    \end{smallmatrix}\right)$,
  with $a,c\in R^\times$. %
  Then $Ga^{-1}$ describes an anisotropic $\kappa$-hermitian form
  on~$H^2$, and we obtain an anisotropic quadratic form $N\operp Nm$,
  with $m\coloneqq ca^{-1}$.

  Thus the $m$-double of~$H$ is an octonion division algebra
  $A = H\oplus Hw$, with multiplication
  $(u+vw)(x+yw) = ux-m\gal{y}v+(yu+v\gal{x})w$,
  see~\ref{doubling}. Then
  $\alpha \colon A\to A \colon x+yw \mapsto \gal{x}+yw$ is an
  $R$-linear non-standard involution, with
  $\Fix\alpha = R\oplus Hw$ and $\Ng\alpha = \Pu{H}$.  That
  involution gives rise to a polarity $\hat\alpha$ of~$\PG[2]A$,
  and the corresponding unital\footnote{ %
    If $\Char{R}=2$ then the absolute points of~$\hat\alpha$ are
    contained in a line (see~\cite[7.3]{MR3100925}).} %
  is isomorphic to $\HU[f]3H$; %
  see~\cite[Sect.\,2, Sect.\,6]{MR3200355}.  So that octonion
  unital also contains a projective $3$-space over~$R$.
\end{proof}


\begin{acks}
  This research was funded by the Deutsche Forschungsgemeinschaft
  under Germany's Excellence Strategy EXC 2044-390685587,
  Mathematics M\"unster: Dynamics-Geometry-Structure.
  
  At an early stage, CLAUDE has hinted at a gap in the explicit
  arguments, and has motivated one of the authors to follow a
  previous idea to prove~\ref{restrictDimGeneral}. 
\end{acks}

\providecommand{\noopsort}[1]{}\def\cprime{$'$}
  \def\polhk#1{\setbox0=\hbox{#1}{\ooalign{\hidewidth
  \lower1.5ex\hbox{`}\hidewidth\crcr\unhbox0}}}

\end{document}